\documentclass[12pt]{amsart}
\usepackage[T1]{fontenc}
\usepackage{lmodern}
\usepackage[letterpaper,margin=0.702in]{geometry}
\usepackage{url}
\usepackage{placeins}
\usepackage{amsmath,amssymb,booktabs,microtype}
\usepackage{tikz}
\newtheorem{theorem}{Theorem}
\newtheorem{lemma}[theorem]{Lemma}
\newtheorem{corollary}[theorem]{Corollary}
\DeclareMathOperator{\CL}{CL}
\DeclareMathOperator{\diam}{diam}
\newcommand{\floor}[1]{\left\lfloor#1\right\rfloor}
\newcommand{\ceil}[1]{\left\lceil#1\right\rceil}
\newcommand{\wt}{\operatorname{wt}}
\title{How to cool a grid}
\author[A.\ Bonato]{Anthony Bonato}
\address{Toronto Metropolitan University, Toronto, Canada}
\email{abonato@torontomu.ca}


\begin{document}
\raggedbottom
\begin{abstract}
We determine the cooling number of every rectangular grid. In each round, cooling spreads from previously cooled vertices to their neighbors, and one additional vertex is cooled if possible. The cooling number $\CL(G)$ is the maximum number of rounds the process can last on $G$. For $1\le m\le n$, we prove that $\CL(P_m\square P_n)=\lfloor(mn+D_m)/(m+1)\rfloor$ and give an explicit formula for the integer $D_m$. For square grids, the cooling number was previously known only up to an additive constant. More generally, write a Cartesian product of paths as $H\square P_n$, where $n$ is the longest side length and $H$ has order $A\ge2$ and diameter $S$. We show that there is an integer $D_H$ depending only on $H$ such that $\CL(H\square P_n)=\lfloor(An+D_H)/(A+1)\rfloor$ for every $n\ge S+1$. For arbitrary side lengths, the cooling number is $S+An/(A+1)+O(\log(S+2))$. For each fixed $d\ge2$, this gives $\CL(P_n^{\square,d})=dn+O(\log n)$; we sharpen this estimate in the case $d=3$.
\end{abstract}

\maketitle

\section{Introduction}

Graph cooling, introduced in~\cite{cooling}, models the spread of a slow-moving influence or contagion in a network. In graph burning, one chooses sources to minimize the time needed to reach every vertex. In graph cooling, one chooses sources to make the process last as long as possible. For background on burning, see~\cite{invitation,survey}.

The \emph{cooling} process on a graph $G$ starts with every vertex uncooled and proceeds in rounds. At the start of each round, every uncooled vertex with a cooled neighbor becomes cooled. We call this step \emph{propagation}. If any vertex remains uncooled, then we choose one as a \emph{source} and cool it. Cooled vertices remain cooled. The process ends as soon as every vertex is cooled. If propagation cools the last vertex, then that round still counts. The \emph{cooled set} consists of all vertices cooled by the end of a given round. A \emph{cooling sequence} lists the sources in the order chosen. The \emph{cooling number} $\CL(G)$ is the maximum number of rounds needed until all vertices are cooled in $G$. A cooling sequence is \emph{optimal} if the process lasts $\CL(G)$ rounds.

\begin{figure}[htbp]
\centering
\begin{tikzpicture}[x=.48cm,y=.48cm,
  open vertex/.style={circle,draw=black!65,fill=white,inner sep=0pt,minimum size=3.6pt},
  cooled vertex/.style={circle,draw,fill=white,inner sep=0pt,minimum size=10pt,font=\scriptsize},
  source/.style={cooled vertex,fill=black,text=white}]
  \foreach \stage/\offset/\heading in
    {1/0/{Round 1},2/7.8/{Round 2},3/15.6/{Round 3},8/23.4/{All eight rounds}} {
    \begin{scope}[shift={(\offset,0)}]
      \foreach \k in {0,...,5} {
        \draw[black!35] (\k,0)--(\k,5) (0,\k)--(5,\k);
      }
      \foreach \x/\y/\when/\isSource in {
        0/0/1/1,1/0/2/0,2/0/2/1,3/0/3/0,4/0/4/0,5/0/5/0,
        0/1/2/0,1/1/3/0,2/1/3/0,3/1/4/0,4/1/5/0,5/1/5/1,
        0/2/3/0,1/2/3/1,2/2/4/0,3/2/5/0,4/2/6/0,5/2/6/0,
        0/3/4/0,1/3/4/0,2/3/5/0,3/3/6/0,4/3/6/1,5/3/7/0,
        0/4/4/1,1/4/5/0,2/4/6/0,3/4/7/0,4/4/7/0,5/4/8/0,
        0/5/5/0,1/5/6/0,2/5/7/0,3/5/7/1,4/5/8/0,5/5/8/1} {
        \ifnum\when>\stage\relax
          \node[open vertex] at (\x,\y) {};
        \else
          \ifnum\isSource=1\relax
            \node[source] at (\x,\y) {\when};
          \else
            \node[cooled vertex] at (\x,\y) {\when};
          \fi
        \fi
      }
      \node[font=\small] at (2.5,-.95) {\heading};
    \end{scope}
  }
\end{tikzpicture}
\caption{Cooling a $6\times6$ Cartesian grid. A number gives the round in which a vertex first cools. Black vertices are sources, white numbered vertices cool by propagation, and smaller white vertices are still uncooled.}
\label{fig:coolingsix}
\end{figure}
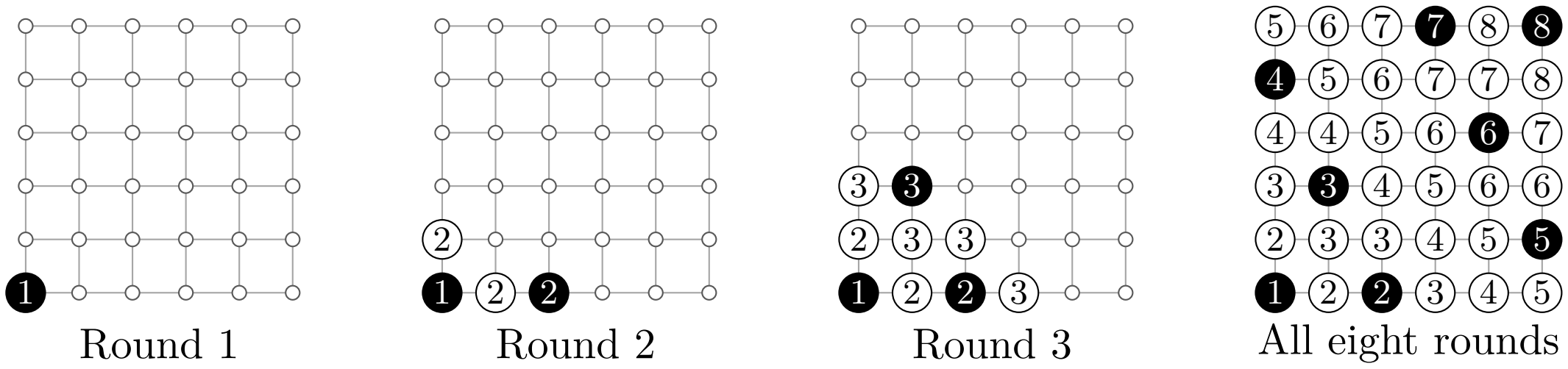

Figure~\ref{fig:coolingsix} shows a strategy that lasts eight rounds on a $6\times6$ grid. Its optimality follows from Corollary~\ref{cor:exactsquare}.

We call a Cartesian product of paths a \emph{grid} and write $G(n_1,n_2,\ldots,n_d)=P_{n_1}\square P_{n_2}\square\cdots\square P_{n_d}$ for the grid with \emph{side lengths} $1\le n_1\le\cdots\le n_d$. Its vertex set is $\prod_{i=1}^d\{0,1,\ldots,n_i-1\}$. Two vertices are adjacent precisely when they differ by one in a single coordinate and agree in all others. We may omit factors $P_1$. If every factor is $P_1$, then the grid is a single vertex. We write $P_n^{\square,d}$ for the product of $d$ copies of $P_n$.

For square grids, the authors of~\cite{cooling} proved that choosing the first uncooled vertex in simplicial order after each propagation step gives an optimal strategy. They also estimated how many rounds this strategy lasts. Corollary~\ref{cor:exactsquare} gives the exact cooling number for every $n$. For rectangular grids with $1\le m\le n$, Lemma~3.3 in~\cite{products} gives the lower bound
\[
\CL(P_m\square P_n)\ge m+n-1-2\floor{\log_2(m+1)}-\floor{\frac{n-m+2}{m+1}}.
\]
Theorem~\ref{thm:rectexact} improves this lower bound to an exact formula for every rectangular grid. Cooling has also been studied on generalized Petersen graphs~\cite{SW}. Ambrose et al.~\cite{strongpaths} proved that the strong product of $d$ copies of $P_n$ has cooling number $n$ for all $d,n\ge2$. Related processes on graphs include liminal burning~\cite{liminal} and the burning game~\cite{burninggame}.

The external boundary of the cooled set consists precisely of the vertices that cool at the next propagation step. The optimal strategy for square grids rests on two properties of initial segments of the simplicial order. They minimize the number of vertices in the external boundary among sets of a given cardinality, and their closed neighborhoods are again initial segments. Both properties hold in every dimension by the grid isoperimetric theorem~\cite{BL,OS}.

In Section~\ref{sec:isoperimetric}, we derive a recurrence for the number of cooled vertices after each round of an optimal strategy. Solving this recurrence for rectangles gives the exact formula in Theorem~\ref{thm:rectexact}. In Section~\ref{sec:crosssection}, we write a grid as $H\square P_n$, where $n$ is the longest side length and $H$ has order $A\ge2$ and diameter $S$. Theorem~\ref{thm:crosssection} gives an exact formula for $\CL(H\square P_n)$ whenever $n\ge S+1$. Using this formula and lower bounds from isometric rectangles, we prove in Theorem~\ref{thm:mainterm} that $\CL(H\square P_n)=S+An/(A+1)+O(\log(S+2))$ for arbitrary side lengths. For equal-sided grids of fixed dimension $d\ge2$, this gives $\CL(P_n^{\square,d})=dn+O(\log n)$. For the cubic grid, the diameter bound is $3n-2$. Theorem~\ref{thm:cubic-iterated-log} shows that $\CL(P_n^{\square,3})=3n-2-\Theta(\log^* n)$, where $\log^* n$ denotes the iterated logarithm of $n$.

All graphs are finite, simple, and undirected. We write $V(G)$ for the vertex set of $G$, $\diam(G)$ for its diameter, and $d_G(u,v)$ for the distance between $u$ and $v$. We omit the subscript when the graph is clear. Throughout, $m$ and $n$ denote positive integers. The vertices of the path $P_n$ are labeled $0,1,\ldots,n-1$. We use $\log$ for the natural logarithm. For graph-theoretic terminology, see~\cite{west}, and for graph products, see~\cite{HIK}.

\section{Isoperimetric cooling}\label{sec:isoperimetric}

For a grid $G=G(n_1,n_2,\ldots,n_d)$, we have $|V(G)|=\prod_{i=1}^d n_i$ and $d(u,v)=\sum_{i=1}^d|u_i-v_i|$. In particular, opposite corners are at distance $\diam(G)=\sum_{i=1}^d(n_i-1)$. In any connected graph $G$, the first source reaches every vertex within $\diam(G)$ further rounds, giving the bound first stated in~\cite{cooling}:
\begin{equation}\label{eq:diameter}
\CL(G)\le\diam(G)+1.
\end{equation}

The \emph{external vertex boundary} $\partial X$ of a set $X\subseteq V(G)$ consists of the vertices outside $X$ with a neighbor in $X$. Its \emph{inner vertex boundary} $\partial_{\mathrm{in}}X$ consists of the vertices in $X$ with a neighbor outside $X$. Propagation replaces a cooled set $X$ by its \emph{closed neighborhood} $N[X]=X\cup\partial X$. The minimum number of vertices propagation can add to a set of cardinality $s$ is $\Phi_G(s)=\min_{|X|=s}|\partial X|$. This function is the \emph{vertex-isoperimetric profile} of $G$, with $\Phi_G(0)=\Phi_G(|V(G)|)=0$. For integers $s$ and $t$ satisfying $0\le s\le s+t\le |V(G)|$, the relative isoperimetric inequality in Section~3 of~\cite{cooling} gives
\begin{equation}\label{eq:relativeiso}
\Phi_G(s+t)\ge\Phi_G(s)-t.
\end{equation}
Note that $s+\Phi_G(s)$ is nondecreasing in $s$.

For an ordering $v_1,v_2,\ldots,v_N$ of $V(G)$, let $I_s=\{v_1,v_2,\ldots,v_s\}$ be its \emph{initial segment} of cardinality $s$, with $I_0=\varnothing$. We call the ordering \emph{isoperimetric} when every $I_s$ has minimum external boundary and its closed neighborhood is again an initial segment. Hence, $|\partial I_s|=\Phi_G(s)$ and $N[I_s]=I_{s+\Phi_G(s)}$ for every $s$.

The isoperimetric recurrence in Theorem~5 of~\cite{cooling} gives an upper bound on the cooling number of every nonempty graph. For square grids, choosing sources in simplicial order attains this bound by Theorem~6 in~\cite{cooling}. The same argument applies to any graph with an isoperimetric ordering.

\begin{theorem}\label{thm:optimal}
Let $G$ be a nonempty graph of order $N$ with an isoperimetric ordering. Define $x_1=1$ and, for $t\ge1$, let
\begin{equation}\label{eq:recurrence}
x_{t+1}=\min\{N,x_t+\Phi_G(x_t)+1\}.
\end{equation}
The cooling number $\CL(G)$ is the first index $t$ for which $x_t=N$. Choosing the first uncooled vertex in the ordering after each propagation step gives an optimal cooling sequence.
\end{theorem}

\begin{proof}
Let $T$ be the first index for which $x_T=N$. Every strategy cools $x_1=1$ vertex in the first round. Suppose a strategy has cooled $s\ge x_t$ vertices by the end of round $t$ and the process continues. After propagation in round $t+1$, the cooled set has cardinality at least $s+\Phi_G(s)\ge x_t+\Phi_G(x_t)$ by~\eqref{eq:relativeiso}. If any vertex remains uncooled, then a source cools one more. Thus, at least $x_{t+1}$ vertices are cooled by the end of the round. By induction, every strategy finishes by round $T$, so $\CL(G)\le T$.

We show that the stated strategy lasts $T$ rounds. The first source gives the initial segment $I_1$. If the cooled set at the end of round $t<T$ is $I_{x_t}$, then propagation gives its closed neighborhood $I_{x_t+\Phi_G(x_t)}$. If any vertex remains uncooled, then the next source extends this segment by one. Thus, the cooled set at the end of round $t+1$ is $I_{x_{t+1}}$, including the case in which propagation cools the last vertex. By induction, the strategy first cools all $N$ vertices in round $T$, so $\CL(G)=T$.
\end{proof}

For distinct vectors $u$ and $v$, let $j$ be the first coordinate in which they differ. In \emph{lexicographic order}, $u$ precedes $v$ when $u_j<v_j$. In \emph{decreasing lexicographic order}, $u$ precedes $v$ when $u_j>v_j$.

For a vertex $v=(v_1,v_2,\ldots,v_d)$ of $G(n_1,n_2,\ldots,n_d)$, its \emph{weight} is $\wt(v)=\sum_{i=1}^d v_i$. Vertices of a given weight form a \emph{weight level}, also called a \emph{diagonal} in a rectangle. The \emph{simplicial order} lists vertices by increasing weight, with ties broken by decreasing lexicographic order. We follow the convention in Section~2.2 of~\cite{OS}, where this tie-breaking rule is called \emph{anti-lexicographic order}. An initial segment contains all vertices of smaller weight than its last vertex, together with an initial part of that vertex's weight level.

For example, the simplicial order on $G(2,3)$ is $(0,0),(1,0),(0,1),(1,1),(0,2),(1,2)$. The initial segment $\{(0,0),(1,0)\}$ has two vertices in its boundary. If we use the second coordinate to break ties, then the first two vertices are $(0,0)$ and $(0,1)$, and their boundary contains three vertices. For square grids, the order used in Section~3 of~\cite{cooling} breaks ties by increasing the first coordinate. Interchanging the coordinates gives our order on a square.

Bollob\'as and Leader~\cite{BL} and, independently, Moghadam~\cite{moghadam} proved the following \emph{grid isoperimetric theorem} (see also Theorem~2.5 in~\cite{OS}).

\begin{theorem}\label{thm:gridiso}
Let $G=G(n_1,n_2,\ldots,n_d)$, where $d\ge1$ and $1\le n_1\le\cdots\le n_d$. The simplicial order on $G$ is isoperimetric. For each integer $s$ with $0\le s\le |V(G)|$, its initial segment $I_s$ satisfies
\[
|\partial I_s|=\min_{\substack{X\subseteq V(G)\\|X|=s}}|\partial X|=\Phi_G(s), \quad N[I_s]=I_{s+\Phi_G(s)}.
\]
\end{theorem}

The theorem includes paths, and deleting a factor $P_1$ preserves simplicial order. The \emph{simplicial strategy} chooses the first uncooled vertex in simplicial order after each propagation step, provided one remains. By Theorem~\ref{thm:optimal}, this strategy is optimal on every grid.

For both rectangles and higher-dimensional grids, we count the rounds of the simplicial strategy by writing the grid as $H\square P_n$, where $n$ is the longest side length. If the boundary of the cooled set contains $|V(H)|$ vertices at the start of a round, then propagation cools $|V(H)|$ vertices. If any vertex remains uncooled, then the source cools one more in that round. For rectangles, $H=P_m$, and the lengths of the diagonals give the boundary cardinalities needed to evaluate the recurrence. For fixed $H$ and sufficiently large $n$, increasing $n$ lengthens the middle range of values of $s$ for which $\Phi_G(s)=|V(H)|$. The boundary counts at the two ends depend only on $H$.

\section{Exact cooling numbers of rectangles}\label{sec:rectangles}

Fix $1\le m\le n$. To apply~\eqref{eq:recurrence} to $G(m,n)$, we count the boundary of an initial segment according to the last diagonal it meets. For $0\le t\le m+n-2$, the \emph{diagonal of weight $t$} is
\[
\mathcal{L}_t=\{(i,j):0\le i<m,\ 0\le j<n,\ i+j=t\}.
\]
A nonempty initial segment ending on $\mathcal{L}_t$ contains all earlier diagonals and the first $p$ vertices of $\mathcal{L}_t$ in decreasing order of their first coordinate.

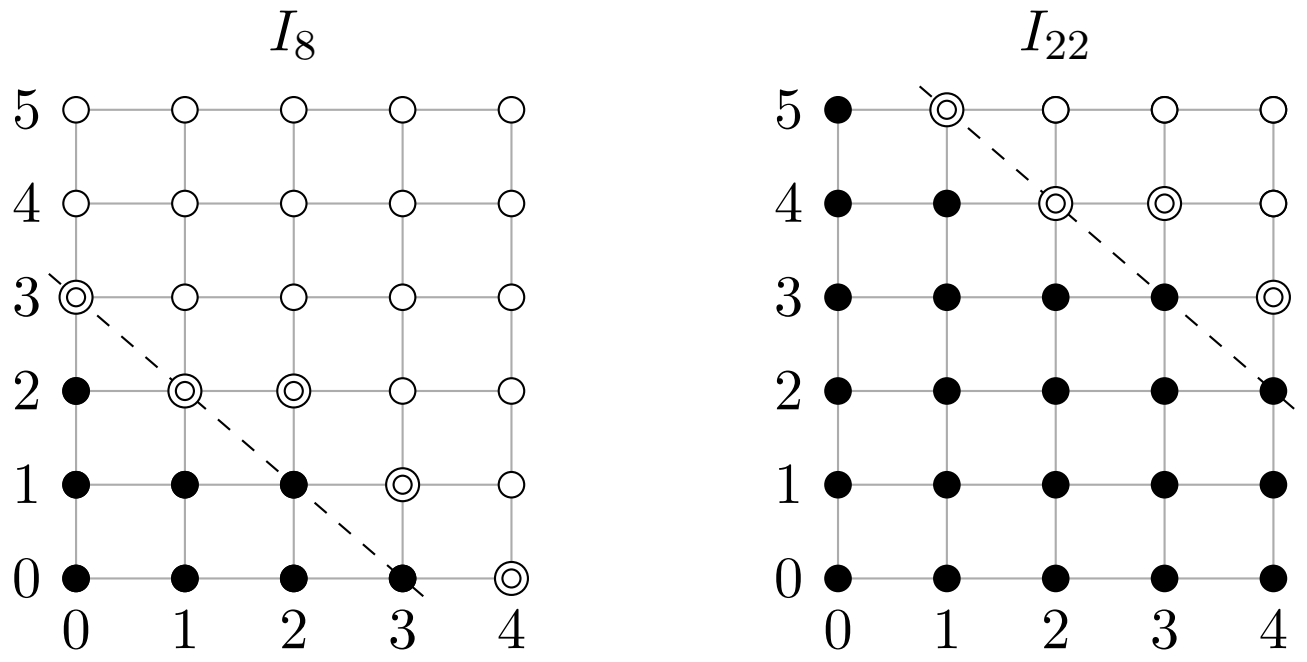
\begin{figure}[htbp]
\centering
\begin{tikzpicture}[
  x=0.72cm,y=0.62cm,
  vertex/.style={circle,draw=black,fill=white,inner sep=0pt,
                 minimum size=4.8pt},
  selected/.style={vertex,fill=black},
  boundary/.style={vertex,double=white,double distance=1pt},
  every node/.style={font=\small}
]
  \foreach \offset/\segmentsize/\basefill in {0/8/white,7/22/black} {
    \begin{scope}[shift={(\offset,0)}]
      \node at (2,5.8) {$I_{\segmentsize}$};

      \foreach \i in {0,...,4} {
        \draw[gray!65] (\i,0)--(\i,5);
        \node[below] at (\i,-0.12) {$\i$};
      }
      \foreach \j in {0,...,5} {
        \draw[gray!65] (0,\j)--(4,\j);
        \node[left] at (-0.12,\j) {$\j$};
      }

      \ifnum\segmentsize=8\relax
        \draw[dashed] (-0.25,3.25)--(3.25,-0.25);
      \else
        \draw[dashed] (0.75,5.25)--(4.25,1.75);
      \fi

      \foreach \i in {0,...,4} {
        \foreach \j in {0,...,5} {
          \node[vertex,fill=\basefill] at (\i,\j) {};
        }
      }

      \ifnum\segmentsize=8\relax
        \foreach \i/\j in {0/0,1/0,0/1,2/0,1/1,0/2,3/0,2/1} {
          \node[selected] at (\i,\j) {};
        }
        \foreach \i/\j in {1/2,0/3,4/0,3/1,2/2} {
          \node[boundary] at (\i,\j) {};
        }
      \else
        \foreach \i/\j in {4/5,3/5,4/4,2/5} {
          \node[vertex] at (\i,\j) {};
        }
        \foreach \i/\j in {1/5,2/4,3/4,4/3} {
          \node[boundary] at (\i,\j) {};
        }
      \fi
    \end{scope}
  }
\end{tikzpicture}
\caption{Two initial segments in $G(5,6)$. Black vertices belong to the segment, double circles mark its external boundary, and single open circles lie outside its closed neighborhood. On the left, $I_8$ contains the first two vertices of $\mathcal{L}_3$ (dashed). Its boundary consists of the other two vertices on $\mathcal{L}_3$ and three on $\mathcal{L}_4$. On the right, $I_{22}$ ends on $\mathcal{L}_6$ (dashed). Reflecting each vertex $(i,j)$ to $(4-i,5-j)$ sends the eight vertices outside $I_{22}$ to $I_8$ and the four double-circled vertices to the inner boundary of $I_8$.}
\label{fig:partialdiagonal}
\end{figure}

Figure~\ref{fig:partialdiagonal} illustrates the two boundary counts used in the proof of Lemma~\ref{lem:rectangleprofile}. Near the starting corner, we count neighbors on the last diagonal and the next. Near the opposite corner, reflection lets us count the inner boundary of a smaller initial segment.

Write $T_j=\binom{j+1}{2}=j(j+1)/2$ for the $j$th \emph{triangular number}, where $j\ge0$; see~\cite{GKP}. The first $j$ diagonals contain $T_j$ vertices for $0\le j\le m$. Set $\rho(0)=0$. For a positive integer $s$, its \emph{triangular index} $\rho(s)$ is the unique integer $j$ such that $T_{j-1}<s\le T_j$.

In the middle range, the boundary contains \(m\) vertices. Together with the two corner counts illustrated in Figure~\ref{fig:partialdiagonal}, this gives the following profile.

\begin{lemma}\label{lem:rectangleprofile}
For $1\le m\le n$ and $1\le s<mn$,
\begin{equation}\label{eq:profile}
\Phi_{G(m,n)}(s)=\min\{m,\rho(s)+1,\rho(mn-s)\}.
\end{equation}
\end{lemma}
\begin{proof}
For $m=1$, the grid is a path. Each nonempty proper initial segment $\{0,\ldots,s-1\}$ has external boundary $\{s\}$, so $\Phi_{G(1,n)}(s)=1$.

Assume $m\ge2$. By Theorem~\ref{thm:gridiso}, it suffices to count the vertices in $\partial I_s$. Let $\mathcal{L}_t$ be the last diagonal that $I_s$ meets. Every unselected vertex on $\mathcal{L}_t$ has a neighbor on the preceding diagonal, which lies in $I_s$. For $t=0$, the only vertex of $\mathcal{L}_0$ is already selected. The rest of the boundary lies on $\mathcal{L}_{t+1}$ and comes from increasing one coordinate of a selected vertex on $\mathcal{L}_t$.

Suppose $s\le T_{m-2}$ and write $s=T_{j-1}+p$, where $j=\rho(s)$ and $1\le p\le j$. The last diagonal, $\mathcal{L}_{j-1}$, has $j-p$ unselected vertices. Its $p$ consecutive selected vertices have $p+1$ distinct neighbors on $\mathcal{L}_j$. All these neighbors lie in the rectangle since $j\le m-2\le n-2$. The boundary has cardinality $(j-p)+(p+1)=j+1$.

Now suppose that $T_{m-2}<s<mn-T_{m-1}$. The diagonals after $\mathcal{L}_{n-1}$ have lengths $m-1,m-2,\ldots,1$, so the upper bound on $s$ means that $I_s$ has yet to complete $\mathcal{L}_{n-1}$. If the initial segment ends with $p$ vertices of $\mathcal{L}_{m-2}$, then its boundary contains $m-1-p$ vertices in that diagonal and $p+1$ vertices in the next, giving $m$ boundary vertices.

Every diagonal of weight $t$ with $m-1\le t\le n-1$ has $m$ vertices. Its first $p$ vertices have first coordinates $m-1,m-2,\ldots,m-p$. When $1\le p<m$, increasing the second coordinate gives $p$ distinct neighbors in the next diagonal. Increasing the first coordinate either leaves the rectangle or produces one of those same neighbors. For $t=n-1$, the only vertex whose second coordinate cannot be increased has first coordinate zero. It is last and is not among these $p$ vertices. The boundary therefore contains $m-p$ vertices in the current diagonal and $p$ in the next one. If $I_s$ ends with the complete diagonal $\mathcal{L}_t$, where $m-1\le t<n-1$, then its boundary is $\mathcal{L}_{t+1}$, which has $m$ vertices. These counts cover the middle range. Completing the diagonal of weight $n-1$ leaves $1+2+\cdots+(m-1)=T_{m-1}$ vertices, so its initial segment has cardinality $mn-T_{m-1}$.

Finally, suppose $q=mn-s\le T_{m-1}$. Reflecting each vertex $(i,j)$ to $(m-1-i,n-1-j)$ preserves adjacency and reverses simplicial order. This reflection sends the complement of $I_s$ to $I_q$ and $\partial I_s$ to $\partial_{\mathrm{in}}I_q$.

Write $q=T_{j-1}+p$, where $j=\rho(q)$ and $1\le p\le j$. Each of the $p$ selected vertices on $\mathcal{L}_{j-1}$ has a neighbor outside $I_q$ on $\mathcal{L}_j$. If $j\ge2$, then the preceding diagonal $\mathcal{L}_{j-2}$ contributes another $j-p$ vertices. The first $p-1$ vertices of this diagonal have both their neighbors on $\mathcal{L}_{j-1}$ in $I_q$, and each of its other $j-p$ vertices has a neighbor outside $I_q$. For $j=1$, the contribution is also $j-p=0$. No earlier diagonal meets the inner boundary, and all the neighbors counted lie in the rectangle since $j\le m-1$. Hence, $|\partial I_s|=|\partial_{\mathrm{in}}I_q|=p+(j-p)=j$.

In the first range, $\rho(s)+1<m\le\rho(mn-s)$. In the middle range, both triangular-index terms are at least $m$. In the final range, $\rho(mn-s)<m\le\rho(s)+1$. The three boundary counts therefore give~\eqref{eq:profile}.
\end{proof}

Suppose $m\ge2$ and consider the simplicial strategy. In the middle range of Lemma~\ref{lem:rectangleprofile}, each round cools $m$ vertices by propagation and one more as a source if a vertex remains uncooled. To count the initial and final rounds, we use two sequences. In the initial rounds, $u_j$ counts the vertices cooled by the end of round $j$. If $u_j\le T_{m-2}$, then the boundary contains $\rho(u_j)+1$ vertices, so propagation and the next source together cool $\rho(u_j)+2$ more vertices.

For the final rounds, we work backward. We define $v_j$ so that, whenever $1\le q\le T_{m-1}$ vertices remain uncooled, at least $j$ further rounds are needed precisely when $q\ge v_j$. In this range the boundary contains $\rho(q)$ vertices. For at least $j$ rounds to remain after the next round, we therefore need $q-\rho(q)-1\ge v_j$. As we show in the proof of Theorem~\ref{thm:rectexact}, this inequality holds precisely when $q\ge v_j+\rho(v_j+1)+2$. Thus, we set $u_1=v_1=1$ and, for $j\ge1$, define
\begin{equation}\label{eq:uv}
\begin{aligned}
u_{j+1}&=u_j+\rho(u_j)+2,\\
v_{j+1}&=v_j+\rho(v_j+1)+2.
\end{aligned}
\end{equation}

Let $a$ be the first index with $u_a>T_{m-2}$ and $b$ the last index with $v_b\le T_{m-1}$. Both exist since the sequences increase without bound and $v_1=1\le T_{m-1}$. Thus, $a$ is the first round that ends in the middle range, and $b$ is the greatest number of rounds needed once at most $T_{m-1}$ vertices remain uncooled. The following constant accounts for the initial and final rounds in the formula for the cooling number. Set $D_1=2$ and, for $m\ge2$, define
\[
D_m=(m+1)(a+b)-u_a-v_b.
\]
For example, if $m=5$, then the first three terms of $(u_j)$ are $1,4,9$. Since $T_3=6$, we have $a=3$ and $u_a=9$. The first four terms of $(v_j)$ are $1,5,10,17$. Since $T_4=10$, we have $b=3$ and $v_b=10$. Thus, $D_5=6(3+3)-9-10=17$. Lemma~\ref{lem:rectangleconstant} gives an explicit formula for $D_m$.

We now determine the cooling number of every rectangular grid.

\begin{theorem}\label{thm:rectexact}
For integers $1\le m\le n$,
\begin{equation}\label{eq:rectexact}
\CL(P_m\square P_n)=\floor{\frac{mn+D_m}{m+1}}.
\end{equation}
\end{theorem}
\begin{proof}
For $m=1$, the simplicial strategy cools one endpoint of the path in the first round. Each subsequent round cools the next two vertices, or the last vertex if only one remains. Thus, $\CL(P_n)=\floor{(n+2)/2}$, as required.

Assume $m\ge2$ and use the optimal strategy from Theorem~\ref{thm:optimal}. As long as $x_j\le T_{m-2}$, Lemma~\ref{lem:rectangleprofile} gives $x_{j+1}=x_j+\rho(x_j)+2$. Hence, $x_a=u_a$. Each increment in this range is at most $m$, so
\[
T_{m-2}<u_a\le T_{m-2}+m=T_{m-1}+1<mn-T_{m-1}.
\]
The upper bound also holds when $a=1$, since $u_1=1$. Thus, round $a$ ends in the middle range with $mn-u_a$ vertices uncooled.

We first count the rounds remaining when $1\le q\le T_{m-1}$ vertices are uncooled. We claim that at least $j$ further rounds are needed precisely when $q\ge v_j$. This holds for $j=1$ since $v_1=1$. One round leaves $\max\{0,q-\rho(q)-1\}$ vertices uncooled, so the induction step amounts to showing that $q-\rho(q)-1\ge v_j$ precisely when $q\ge v_{j+1}$.

Put $r=\rho(v_j+1)$. Since $T_{r-1}\le v_j<T_r$, we have
\[
T_r+2\le v_j+r+2=v_{j+1}\le T_{r+1}.
\]
Thus, $v_{j+1}-1$ and $v_{j+1}$ both have triangular index $r+1$. At these two values of $q$, the quantity $q-\rho(q)-1$ equals $v_j-1$ and $v_j$, respectively. Since $\rho(q)$ increases by at most one when $q$ increases by one, $q-\rho(q)-1$ is nondecreasing. This proves the claim.

We now determine the thresholds in the middle range. With $T_{m-1}$ vertices uncooled, exactly $b$ rounds remain, since $v_b\le T_{m-1}<v_{b+1}$. One round from this point leaves fewer than $v_b$ vertices uncooled. Since $\rho(T_{m-1})=m-1$, it follows that $T_{m-1}-m<v_b$. In particular, $v_b+m+1>T_{m-1}$.

Under the simplicial strategy, the number of rounds remaining is nondecreasing in the number of uncooled vertices, by~\eqref{eq:relativeiso} and~\eqref{eq:recurrence}. Thus, $v_b$ is also the threshold for $b$ further rounds when we include the middle range. To last $b+1$ rounds from the middle range, the process must leave at least $v_b$ vertices uncooled after one round. Since a middle round cools $m+1$ vertices or finishes the process, this occurs precisely when $q\ge v_b+m+1$. Each further threshold increases by $m+1$ for the same reason. Thus, if the cooled set is in the middle range and $q$ vertices remain uncooled, then at least $b+h$ further rounds are needed precisely when $q\ge v_b+h(m+1)$, for every integer $h\ge0$.

At the end of round $a$, there are $q=mn-u_a$ vertices uncooled. Taking the largest $h$ for which $q\ge v_b+h(m+1)$ gives
\[
\CL(P_m\square P_n)
=a+b+\floor{\frac{mn-u_a-v_b}{m+1}}
=\floor{\frac{mn+D_m}{m+1}},
\]
by the definition of $D_m$.
\end{proof}

To evaluate the constant $D_m$ in Theorem~\ref{thm:rectexact}, we determine which triangular indices are skipped by each of the sequences $(u_j)$ and $(v_j+1)$. Both sequences satisfy the same recurrence. If the current term is a triangular number, then the index increases by two. Otherwise, it increases by one.

\begin{lemma}\label{lem:rectangleconstant}
For $m\ge2$, let $k=\floor{\log_2(m+1)}$ and $\ell=\floor{\log_2((m+1)/3)}$. We then have that
\begin{equation}\label{eq:explicitconstant}
D_m=(m+1)(m-k-\ell-2)+2^{k+1}+3\cdot2^{\ell+1}-3.
\end{equation}
\end{lemma}
\begin{proof}
Adding the differences $u_{j+1}-u_j$ for $1\le j<a$ gives $u_a-u_1$. Similarly, adding $v_{j+1}-v_j$ for $1\le j<b$ gives $v_b-v_1$. Since $u_1=v_1=1$, it follows from~\eqref{eq:uv} that
\[
u_a=1+\sum_{j=1}^{a-1}\bigl(\rho(u_j)+2\bigr)
\quad\text{and}\quad
v_b=1+\sum_{j=1}^{b-1}\bigl(\rho(v_j+1)+2\bigr).
\]
Substituting into $D_m=(m+1)(a+b)-u_a-v_b$ and collecting terms gives
$$
D_m=2m+\sum_{j=1}^{a-1}\bigl(m-1-\rho(u_j)\bigr)
       +\sum_{j=1}^{b-1}\bigl(m-1-\rho(v_j+1)\bigr).
       $$
In the first sum, $j<a$ precisely when $\rho(u_j)\le m-2$. In the second sum, $j<b$ precisely when $v_{j+1}\le T_{m-1}$, or equivalently, when $\rho(v_{j+1})\le m-1$. By the proof of Theorem~\ref{thm:rectexact}, the triangular index of $v_{j+1}$ is one greater than that of $v_j+1$, so the condition becomes $\rho(v_j+1)\le m-2$. Thus, each triangular index $r\le m-2$ contributes $m-1-r$ to the first sum if it occurs among the $\rho(u_j)$ and to the second sum if it occurs among the $\rho(v_j+1)$.

It remains to determine which triangular indices are skipped. The sequences $(u_j)_{j\ge1}$ and $(v_j+1)_{j\ge1}$ start at $1$ and $2$, respectively. By~\eqref{eq:uv}, if $x$ is a term of either sequence and $r=\rho(x)$, then the next term is $x+r+2$. If $x<T_r$, then the index increases from $r$ to $r+1$, and the gap to the corresponding triangular number decreases by one, since
\[
T_{r+1}-(x+r+2)=T_r-x-1.
\]
If $x=T_r$, then the next term is $T_{r+1}+1$, so the sequence skips index $r+1$.

When the sequence skips index $q$, it reaches $T_q+1$, which has index $q+1$. Since $T_{q+1}-(T_q+1)=q$, the gap is now $q$. Each of the next $q$ steps reduces the gap by one and increases the index by one. Thus, the gap reaches zero at index $(q+1)+q=2q+1$. The term there is $T_{2q+1}$, so the following step skips index $2q+2$.

The first sequence starts at $1=T_1$ and skips index $2$. The second starts at $2=T_1+1$, so its first missing index is $1$. If $q$ is a missing index, then the next is $2q+2.$ Since $(2q+2)+2=2(q+2),$ the missing indices are $2^h-2$ for $h\ge2$ in the first sequence and $3\cdot2^h-2$ for $h\ge0$ in the second.

Counting every index from $1$ to $m-2$ in both sums would give $2m+2\sum_{r=1}^{m-2}(m-1-r)=2m+(m-1)(m-2)$. Subtracting the contributions of the missing indices gives
\[
D_m=2m+(m-1)(m-2)
    -\sum_{h=2}^{k}(m+1-2^h)
    -\sum_{h=0}^{\ell}(m+1-3\cdot2^h),
\]
where a final summand may be zero. Evaluating the sums gives~\eqref{eq:explicitconstant}.
\end{proof}

The explicit formula gives $D_m=m^2-2m\log_2m+O(m)$ as $m\to\infty$. Theorem~\ref{thm:rectexact} gives the exact cooling number of every rectangular grid, improving the lower bound in Lemma~3.3 of~\cite{products}. For square grids, Theorem~7 of~\cite{cooling} gave the estimate $\CL(P_n\square P_n)=2n-2\log_2 n+O(1)$. Taking $m=n$ in Theorem~\ref{thm:rectexact} gives the following exact formula.

\begin{corollary}\label{cor:exactsquare}
For every integer $n\ge1$,
\begin{equation}\label{eq:exactsquare}
\CL(P_n\square P_n)
=2n-1-\floor{\log_2\frac{3n+4}{5}}
      -\floor{\log_2\frac{3n+4}{7}}.
\end{equation}
\end{corollary}
\begin{proof}
For $n=1$, both sides equal one. Assume $n\ge2$, and take $k$ and $\ell$ from Lemma~\ref{lem:rectangleconstant} with $m=n$. Substituting~\eqref{eq:explicitconstant} into~\eqref{eq:rectexact} gives
\[
\CL(P_n\square P_n)
=2n-k-\ell-3+
\floor{\frac{2^{k+1}+3\cdot2^{\ell+1}-2}{n+1}}.
\]
Since both $2^{k+1}$ and $3\cdot2^{\ell+1}$ are greater than $n+1$ and at most $2(n+1)$, the last floor equals three if $3n+4<2^{k+1}+3\cdot2^{\ell+1}$ and equals two otherwise.

By definition, $\ell$ is either $k-2$ or $k-1$. If $\ell=k-2$, then $5\cdot2^{k-1}\le 3n+4<5\cdot2^k$, so the floor with denominator $5$ in~\eqref{eq:exactsquare} equals $k-1$. The floor with denominator $7$ equals $\ell$ if $3n+4<7\cdot2^{k-1}$ and $\ell+1$ otherwise. Since $2^{k+1}+3\cdot2^{\ell+1}=7\cdot2^{k-1}$, the floor in the preceding display equals three when $3n+4<7\cdot2^{k-1}$ and two otherwise.

If $\ell=k-1$, then $7\cdot2^{k-1}\le 3n+4<7\cdot2^k$, so the floor with denominator $7$ equals $k-1$. In this case, $2^{k+1}+3\cdot2^{\ell+1}=5\cdot2^k$. If $3n+4<5\cdot2^k$, then the floor in the preceding display equals three and the floor with denominator $5$ equals $k-1$. Otherwise, these floors equal two and $k$, respectively. In either case,~\eqref{eq:exactsquare} follows.
\end{proof}

Table~\ref{tab:smallgrids} lists the values from Theorem~\ref{thm:rectexact} for $1\le m,n\le10$. Interchanging the path factors gives the symmetry across the diagonal.

\begin{table}[!htbp]
\centering
\small
\setlength{\tabcolsep}{7pt}
\begin{tabular}{@{}c*{10}{r}@{}}
\toprule
$m\backslash n$ & $1$ & $2$ & $3$ & $4$ & $5$ & $6$ & $7$ & $8$ & $9$ & $10$\\
\midrule
$1$ & 1 & 2 & 2 & 3 & 3 & 4 & 4 & 5 & 5 & 6\\
$2$ & 2 & 2 & 3 & 4 & 4 & 5 & 6 & 6 & 7 & 8\\
$3$ & 2 & 3 & 4 & 4 & 5 & 6 & 7 & 7 & 8 & 9\\
$4$ & 3 & 4 & 4 & 5 & 6 & 7 & 7 & 8 & 9 & 10\\
$5$ & 3 & 4 & 5 & 6 & 7 & 7 & 8 & 9 & 10 & 11\\
$6$ & 4 & 5 & 6 & 7 & 7 & 8 & 9 & 10 & 11 & 12\\
$7$ & 4 & 6 & 7 & 7 & 8 & 9 & 10 & 11 & 12 & 12\\
$8$ & 5 & 6 & 7 & 8 & 9 & 10 & 11 & 11 & 12 & 13\\
$9$ & 5 & 7 & 8 & 9 & 10 & 11 & 12 & 12 & 13 & 14\\
$10$ & 6 & 8 & 9 & 10 & 11 & 12 & 12 & 13 & 14 & 15\\
\bottomrule
\end{tabular}
\caption{The cooling number $\CL(P_m\square P_n)$ for small rectangular grids. The diagonal entries give the cooling numbers of square grids.}
\label{tab:smallgrids}
\end{table}

The first six values of $D_m$ are $2,4,7,11,17,24$. For the ladder $P_2\square P_n$, the value $D_2=4$ gives $\CL(P_2\square P_n)=\ceil{(2n+2)/3}$ for every $n\ge2$.
\FloatBarrier

\section{Cooling numbers of multidimensional grids}\label{sec:crosssection}

\begin{figure}[htbp]
\centering
\begin{tikzpicture}[x=1cm,y=1cm,
  vertex/.style={circle,draw,fill=white,inner sep=0pt,minimum size=4pt}]
  \foreach \t in {0,...,4} {
    \foreach \i in {0,1} {
      \foreach \j in {0,1,2} {
        \coordinate (v\t\i\j) at ({2.25*\t+.64*\i},{.69*\j+.36*\i});
      }
    }
  }
  \foreach \t in {0,...,3} {
    \pgfmathtruncatemacro{\nextt}{\t+1}
    \foreach \i in {0,1} {\foreach \j in {0,1,2} {
      \draw[black!30] (v\t\i\j)--(v\nextt\i\j);
    }}
  }
  \foreach \t in {0,...,4} {
    \ifnum\t=2\relax
      \fill[black!12] (v200)--(v210)--(v212)--(v202)--cycle;
    \fi
    \foreach \i in {0,1} {\draw (v\t\i0)--(v\t\i2);}
    \foreach \j in {0,1,2} {\draw (v\t0\j)--(v\t1\j);}
    \foreach \i in {0,1} {\foreach \j in {0,1,2} {
      \node[vertex] at (v\t\i\j) {};
    }}
    \node[font=\small] at ({2.25*\t+.32},-.35) {$t=\t$};
  }
  \draw[very thick] (v200)--(v201)--(v202)--(v212);
  \foreach \p in {200,201,202,212} {\fill (v\p) circle (2pt);}
  \node[above,font=\small] at (4.82,1.9) {$H=P_2\square P_3$};
\end{tikzpicture}
\caption{The grid $P_2\square P_3\square P_5$ consists of five $H$-layers, where $H=P_2\square P_3$. The shaded layer has $A=6$ vertices. The bold path joins opposite corners of the shaded layer. Its length, $S=3$, is the diameter of the layer. Edges between layers join corresponding vertices.}
\label{fig:crosssection}
\end{figure}
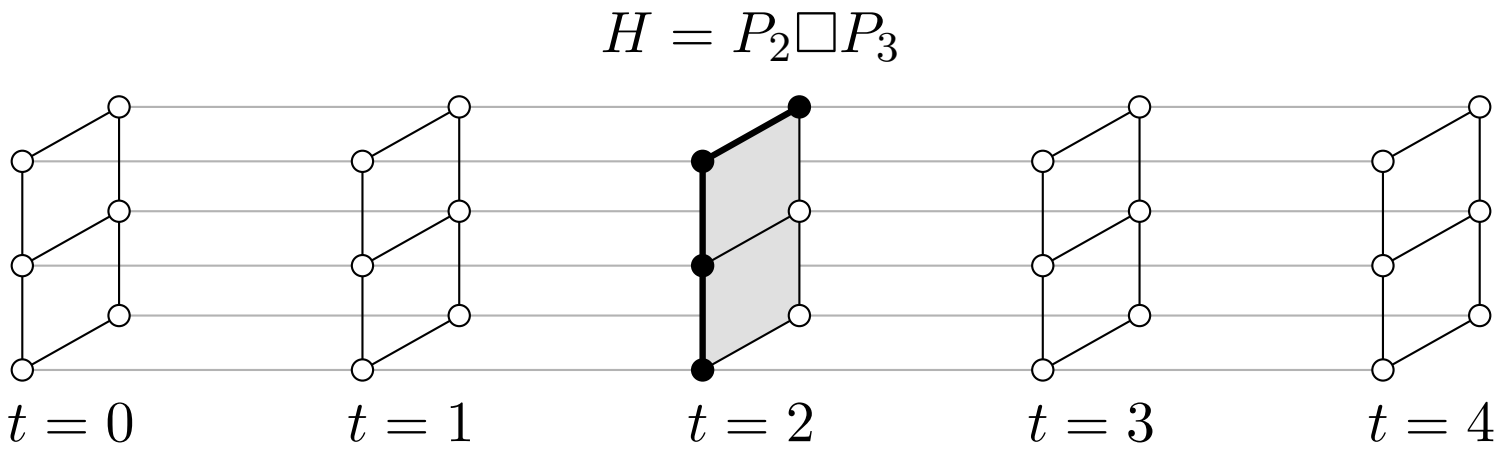

For rectangles of fixed width $m$, increasing the length $n$ extends the range of values of $s$ for which $\Phi_{G(m,n)}(s)=m$. We use the same idea in higher dimensions by fixing all side lengths except the longest. Write $G=H\square P_n$, where $n=n_d$ and $H=G(n_1,n_2,\ldots,n_{d-1})$. Fixing the last coordinate gives an induced copy of $H$, called an \emph{$H$-layer}. Figure~\ref{fig:crosssection} shows the five $H$-layers of $P_2\square P_3\square P_5$, with $H=P_2\square P_3$.

Write $A=|V(H)|$ and $S=\diam(H)$. For $n\ge S+1$, we show that the boundary profile equals $A$ throughout a middle range of cardinalities. Counting the cooling rounds in this range and at either end gives an exact formula for $\CL(H\square P_n)$.

Fix $H$ with $A\ge2$ and suppose $n\ge S+1$. Weight level $r$ consists of the vertices $(x,t)$ with $\wt(x)+t=r$, where $\wt(x)$ is the sum of the coordinates of $x$ in $H$. Within this level, $t$ is determined by $x$, so simplicial order lists the vertices in decreasing lexicographic order of $x$.

Let $L$ be the number of vertices of weight less than $S$. For each $x\in V(H)$, exactly $S-\wt(x)$ choices of $t$ satisfy $\wt(x)+t<S$. Reflection in $H$ replaces each coordinate $x_i$ by $n_i-1-x_i$ and sends a vertex of weight $\wt(x)$ to one of weight $S-\wt(x)$. Thus,
\[
L=\sum_{x\in V(H)}(S-\wt(x))
 =\sum_{x\in V(H)}\wt(x)
 =\frac{AS}{2}.
\]

By Theorem~3.1 of Otachi and Suda~\cite{OS}, the maximum of $\Phi_G$ is $A$ for $n\ge S$. To count the cooling rounds, we also need to know how the profile varies with the cardinality of the cooled set. In this section, the \emph{middle range} consists of the integers $s$ satisfying $L\le s<An-L$. For $H=P_m$, this range begins at $T_{m-1}$, while the middle range in Section~\ref{sec:rectangles} begins at $T_{m-2}+1$. The following lemma shows that increasing $n$ lengthens this range while preserving the profile at both ends.

\begin{lemma}\label{lem:crossprofile}
Let $G=H\square P_n$, where $A\ge2$, $n\ge S+1$, and $L=AS/2$. For every $s$ in the middle range,
\[
\Phi_G(s)=A.
\]
At $s=An-L$, the profile has value $A-1$. For fixed $H$, the values $\Phi_G(s)$ for $0\le s<L$ and $\Phi_G(An-q)$ for $0\le q\le L$ are independent of $n$. Further, $\Phi_G(s)\le A$ for every $0\le s\le An$.
\end{lemma}
\begin{proof}
To see that $\Phi_G(s)\le A$, write $s=kA+p$ with $0\le p<A$. For $s<An$, take all vertices in layers $0$ through $k-1$ and any $p$ vertices in layer $k$. The boundary of this set contains at most $A-p$ vertices in layer $k$ and at most $p$ in layer $k+1$, when that layer exists. For $s=An$, the boundary is empty.

By Theorem~\ref{thm:gridiso}, it suffices to count the boundary of a simplicial initial segment. There are $L$ vertices of weight less than $S$. For $S\le r\le n-1$, weight level $r$ consists of the vertices $(x,r-\wt(x))$ as $x$ ranges over $V(H)$. These $A$ vertices occur in decreasing lexicographic order of $x$.

Take all levels of weight less than $r$ together with the first $p$ vertices of level $r$, where $S\le r\le n-1$ and $0\le p<A$. Each of the $A-p$ unselected vertices of level $r$ has a neighbor at level $r-1$. To count the boundary at level $r+1$, let $X$ be the set of $H$-coordinates of the $p$ selected vertices. Increasing the final coordinate of each selected vertex gives $p$ distinct neighbors at level $r+1$, one for each $x\in X$. This increase is possible even for $r=n-1$, since the only vertex at that level with final coordinate $n-1$ has $x=0$ and comes last. Increasing a coordinate of $H$ gives no further neighbor at level $r+1$. The new $H$-coordinate precedes the old one in decreasing lexicographic order and so belongs to $X$. Thus, the boundary has cardinality $(A-p)+p=A$.

These initial segments cover the middle range, including its least value $L$, for which $r=S$ and $p=0$. Completing level $n-1$ gives an initial segment of cardinality $\sum_x(n-\wt(x))=An-L$. Its boundary is level $n$, with one vertex for each nonzero $x\in V(H)$, giving $A-1$ vertices in all.

For $s<L$, all vertices of $I_s$ have weight at most $S-1$, and their neighbors have weight at most $S$. Since $n-1\ge S$, every such vertex already occurs in $H\square P_{S+1}$. Thus, $\Phi_G(s)$ is independent of $n$ at the lower end.

For the upper end, reflect every coordinate of $G$. This reflection preserves adjacency and reverses simplicial order. It sends the complement of $I_{An-q}$ to $I_q$ and gives $|\partial I_{An-q}|=|\partial_{\mathrm{in}}I_q|$. For $q\le L$, the vertices of $I_q$ have weight at most $S-1$, so their neighbors again have weight at most $S$. Thus, $\Phi_G(An-q)$ is independent of $n$.
\end{proof}

In the simplicial strategy, each round that starts in the middle range adds $A$ vertices by propagation. If any vertex remains uncooled, then the source adds one more. As for rectangles, the initial and final rounds determine the correction to this count.

\begin{theorem}\label{thm:crosssection}
Let $H=G(n_1,n_2,\ldots,n_{d-1})$ be a product of paths with $A\ge2$ vertices and diameter $S$. There is an integer $D_H$, depending only on $H$, such that for every $n\ge S+1$,
\begin{equation}\label{eq:crossfloor}
\CL(H\square P_n)=\floor{\frac{An+D_H}{A+1}}.
\end{equation}
\end{theorem}
\begin{proof}
We count the initial rounds directly and work backward from the final rounds to determine how many rounds remain when the cooled set first contains at least $L$ vertices.

Let $a$ be the first round with $x_a\ge L$ in~\eqref{eq:recurrence}. If $a>1$, then $x_{a-1}\le L-1$ and the increment is at most $A+1$, so $x_a\le L+A$. This bound also holds for $a=1$. Since $An-2L=A(n-S)\ge A$, we have
\[
L\le x_a\le L+A\le An-L.
\]
To reach $x_a$, the recurrence uses only the values $\Phi_G(s)$ with $s<L$. Thus, by Lemma~\ref{lem:crossprofile}, both $a$ and $x_a$ depend only on $H$.

Suppose $0\le q\le L$ vertices remain uncooled. By Lemma~\ref{lem:crossprofile}, the number of further rounds from $I_{An-q}$ depends only on $H$ and $q$. This number is nondecreasing in $q$, since nested initial segments remain nested after each round. Let $b$ be the number of further rounds when $q=L$, and let $w$ be the least $q$ for which $b$ rounds remain. Since $\Phi_G(An-L)=A-1$, one round from $I_{An-L}$ leaves $\max\{0,L-A\}$ vertices uncooled, from which exactly $b-1$ rounds remain. Thus, $L-A<w\le L$.

We extend these thresholds to all initial segments with at least $L$ cooled vertices. If $q>L$ vertices remain uncooled, then the cooled set is in the middle range. One round leaves $\max\{0,q-(A+1)\}$ vertices uncooled. Since $w+A+1>L$, at least $b+1$ rounds remain precisely when $q\ge w+A+1$. Repeating the argument shows that, for every integer $h\ge0$, at least $b+h$ rounds remain precisely when $q\ge w+h(A+1)$.

At the end of round $a$, there are $q=An-x_a\ge L$ vertices uncooled. Taking the largest $h$ for which $q\ge w+h(A+1)$ gives
\[
\CL(H\square P_n)
=a+b+\floor{\frac{An-x_a-w}{A+1}}
=\floor{\frac{An+(A+1)(a+b)-x_a-w}{A+1}}.
\]
This also covers $x_a=An-L$, when $q=L$ and exactly $b$ rounds remain. We obtain~\eqref{eq:crossfloor} with
\begin{equation}\label{eq:crossconstant}
D_H=(A+1)(a+b)-x_a-w.
\end{equation}
Thus, $D_H$ depends only on $H$.
\end{proof}

For fixed $H$ and $n\ge S+1$, increasing $n$ by $A+1$ increases the cooling number by exactly $A$. In particular, $\CL(H\square P_n)=An/(A+1)+O_H(1)$ as $n\to\infty$. For $H=P_m$ with $m\ge2$, the condition $n\ge S+1$ becomes $n\ge m$, and Lemma~\ref{lem:rectangleconstant} gives the constant explicitly. For $H=P_1$, the product is a path and its cooling number is $\floor{(n+2)/2}$.

Table~\ref{tab:crosssections} gives four examples with at least two nontrivial factors in $H$. Each entry can be computed in the single grid $H\square P_{S+1}$. The boundaries of its simplicial initial segments give the profile. Recurrence~\eqref{eq:recurrence} determines $a$ and $x_a$. Applying it with $q$ vertices remaining for $1\le q\le L$ gives $b$ and $w$.
\begin{table}[htbp!]
\centering
\small
\setlength{\tabcolsep}{8pt}
\begin{tabular}{@{}lll@{}}
\toprule
$H$ & $\CL(H\square P_n)$ & Range\\
\midrule
$P_2\square P_2$ & $\lfloor(4n+9)/5\rfloor$ & $n\ge3$\\
$P_2\square P_3$ & $\lfloor(6n+17)/7\rfloor$ & $n\ge4$\\
$P_3\square P_3$ & $\lfloor(9n+31)/10\rfloor$ & $n\ge5$\\
$P_2^{\square,3}$ & $\lfloor(8n+22)/9\rfloor$ & $n\ge4$\\
\bottomrule
\end{tabular}
\caption{Cooling numbers of $H\square P_n$ for four choices of $H$. The stated range in each row is $n\ge S+1$.}
\label{tab:crosssections}
\end{table}

For the first row, $H=P_2\square P_2$, so $A=4$, $S=2$, and $L=4$. The first two rounds in $H\square P_3$ give $x_1=1$ and $x_2=5$. Hence, $a=2$. With $q=1,2,3$ vertices remaining, propagation cools all $q$. With $q=4$, propagation cools three and the source cools the fourth. Thus, $b=1$, $w=1$, and~\eqref{eq:crossconstant} gives $D_H=5(2+1)-5-1=9$.

We now allow the side lengths of $H$ to vary. A subgraph $F$ of $G$ is \emph{isometric} if $d_F(u,v)=d_G(u,v)$ for all $u,v\in V(F)$. By Lemma~2.4 in~\cite{products}, if $F$ is an isometric subgraph of $G$, then $\CL(F)\le\CL(G)$. We use isometric rectangles to obtain a lower bound when $n\le S+1$. For larger $n$, comparing the exact formulas at lengths $n$ and $S+1$ eliminates $D_H$.

\begin{theorem}\label{thm:mainterm}
Let $d\ge2$ and $2\le n_1\le\cdots\le n_d$. With $n=n_d$, $A=\prod_{i<d}n_i$, and $S=\sum_{i<d}(n_i-1)$, the cooling number satisfies
\begin{equation}\label{eq:uniformasymptotic}
\CL(P_{n_1}\square P_{n_2}\square\cdots\square P_{n_d})
=S+\frac{An}{A+1}+O(\log(S+2)).
\end{equation} In particular, for each fixed $d\ge2$, as $n\to\infty$,
\[
\CL(P_n^{\square,d})=dn+O(\log n).
\]
\end{theorem}
\begin{proof}
Write $G=H\square P_n$, where $H=P_{n_1}\square\cdots\square P_{n_{d-1}}$, and let $D=\diam(G)=S+n-1$. Expanding $A=\prod_{i<d}(1+(n_i-1))$ gives $A\ge S+1$. For rectangles with $2\le p\le q\le2p$, Theorem~\ref{thm:rectexact} and the estimate $D_p=p^2+O(p\log(p+1))$ from Lemma~\ref{lem:rectangleconstant} give
\[
\CL(P_p\square P_q)=p+q+O(\log(p+1)).
\]

Suppose $n\le S+1$. The numbers $n_i-1$ sum to $D$, and the largest, $n-1$, is at most $D/2$. We partition these lengths into two groups whose sums lie between $D/3$ and $2D/3$. If one length is at least $D/3$, then it forms the first group. Otherwise, take lengths until their sum first reaches $D/3$. Each length is less than $D/3$ in this case, so the sum is less than $2D/3$. The remaining lengths form the second group.

Write the two sums as $p-1$ and $q-1$, with $p\le q$. In the coordinates of each group, take a shortest path between opposite corners. Since distances add in a Cartesian product, the product of the two paths is an isometric $P_p\square P_q$ in $G$, with $2\le p\le q\le2p$ and $p+q=D+2$. The rectangular estimate gives a lower bound on $\CL(G)$, and the diameter bound~\eqref{eq:diameter} gives the upper bound $D+1$. Since $D\le2S$, these bounds give $\CL(G)=D+O(\log(S+2))$. The difference between $S+An/(A+1)$ and $D$ is $1-n/(A+1)$, which lies between zero and one because $n\le S+1\le A$. This proves~\eqref{eq:uniformasymptotic} for $n\le S+1$.

Now suppose $n>S+1$. At length $S+1$, the preceding case gives $\CL(H\square P_{S+1})=2S+O(\log(S+2))$. Applying Theorem~\ref{thm:crosssection} at lengths $n$ and $S+1$ gives
\begin{align*}
\CL(G)
&=\CL(H\square P_{S+1})+\frac{A(n-S-1)}{A+1}+O(1)\\
&=S+\frac{An}{A+1}+O(\log(S+2)).
\end{align*}
The error from subtracting the floors is less than one. The last equality uses $A\ge S+1$.

If all sides have length $n$, then $S=(d-1)(n-1)$ and $An/(A+1)=n-n/(n^{d-1}+1)$. For fixed $d$, substitution in~\eqref{eq:uniformasymptotic} gives $\CL(P_n^{\square,d})=dn+O(\log n)$.
\end{proof}

For fixed $d$, the equal-sided estimate also follows from Corollary~3.20 in~\cite{products} and the diameter bound. To see the effect of unequal sides, take a three-dimensional grid with $2\le a\le b\le c$. Its layers are $a\times b$ rectangles, so~\eqref{eq:uniformasymptotic} gives
\[
\CL(P_a\square P_b\square P_c)
=a+b-2+\frac{ab}{ab+1}\,c+O(\log(a+b)).
\]
Taking $a=b=n$ and $c=n^3$, for example, gives $\CL(P_n\square P_n\square P_{n^3})=n^3+n+O(\log n)$.

\smallskip

We call $P_n\square P_n\square P_n$ a \emph{cubic grid}. Write $\log^* n$ for the least number of times the base-$2$ logarithm must be applied to $n$ to obtain a value at most one. For cubic grids, Corollary~3.20 in~\cite{products} bounds the difference between $3n-2$ and the cooling number by $O(\log n)$. We show that this difference is $\Theta(\log^* n)$.

\begin{theorem}\label{thm:cubic-iterated-log}
For the cubic grid of side length $n$,
\[
\CL(P_n^{\square,3})=3n-2-\Theta(\log^* n).
\]
\end{theorem}
\begin{proof}
Assume $n\ge3$. Under the optimal simplicial strategy, the cooled vertices form an initial segment. Let $a=(a_1,a_2,a_3)$ be the last cooled vertex in the simplicial order. If cooling is incomplete, then the last vertex after propagation is $a+e_j$, where $j$ is the largest index with $a_j<n-1$ and $e_j$ has a one in coordinate $j$ and zeros elsewhere. To see this, let $b$ come after $a+e_j$ in the same level. Since all coordinates after $j$ are already $n-1$ and the two vertices have equal weight, their first difference occurs before coordinate $j$. Thus, $b$ is lexicographically smaller than $a$, as is every vertex obtained by decreasing a positive coordinate of $b$. Hence, $b$ has no cooled neighbor in the preceding level, while $a+e_j$ is adjacent to $a$.

Each round after the first increases the weight of the last cooled vertex by one, or by two if the new source starts a new level. Call the latter round a \emph{jump}, and call the weight of its source the \emph{jump weight}. The first round ends at weight zero and the last at weight $3(n-1)$. Thus, if there are $J$ jumps, then
\[
\CL(P_n^{\square,3})=3n-2-J.
\]

Consider first the jump weights at most $n-1$. In these levels, every nonnegative triple of the given weight occurs. The first jump ends at $(2,0,0)$. To find the jump following one at $(R,0,0)$, we calculate with unrestricted coordinates until the weight exceeds $n-1$. Suppose the last cooled vertex is $(x,0,z)$ with $x>0$. Propagation reaches $(x,0,z+1)$, and the next source is $(x-1,z+2,0)$. While the second coordinate is positive, each round decreases it by one and increases the third coordinate by two. Thus, when the second coordinate next reaches zero, the last cooled vertex is $(x-1,0,2z+4)$.

For example, suppose $n\ge15$. Starting from $(2,0,0)$, the next two returns to a zero second coordinate occur at $(1,0,4)$ and $(0,0,12)$. Propagation then reaches $(0,0,13)$, and the next source is $(14,0,0)$. In general, starting from $(R,0,0)$ and repeating the calculation $R$ times gives $(0,0,4(2^R-1))$. In the next round, propagation reaches the last vertex of one level, and the source starts the next level at weight $4\cdot2^R-2$. Let $R_1=2$ and $R_{k+1}=4\cdot2^{R_k}-2$. Thus, the jump weights in this range are precisely those $R_k$ with $R_k\le n-1$. Since $2^{R_k}\le R_{k+1}\le 2^{2^{R_k}}$, consecutive terms increase the base-$2$ iterated logarithm by one or two. Counting up to the first term exceeding $n-1$ gives $\Theta(\log^* n)$ jump weights at most $n-1$.

At most one jump has weight between $n$ and $2n-2$, inclusive. The source of any such jump is the first vertex of its level and has first coordinate $n-1$. Before a second jump in this range, propagation would have to reach the last vertex of the preceding level. That level has weight at most $2n-3$, so its last vertex has first coordinate zero. Propagation never decreases the first coordinate of the last cooled vertex. Within each level, the first coordinates run through consecutive integers in nonincreasing order, so choosing the next vertex decreases the first coordinate by at most one. Thus, at least $n-1$ rounds must intervene. Since each intervening round increases the weight by one, the weight is already at least $2n-1$ before a second jump can occur.

For jump weights above $2n-2$, replace each coordinate $a_i$ by $n-1-a_i$. The \emph{reflected weight} is the sum of these new coordinates. It is less than $n-1$, and within each level the reflected triples occur in increasing lexicographic order. Thus, a jump of reflected weight $Q$ ends at $(0,0,Q)$. If $Q=0$, then cooling is complete.

Suppose $Q>0$. We show that if another jump occurs, then its reflected weight is at most $\floor{\log_2 Q}$. In reflected coordinates, propagation decreases the rightmost positive coordinate by one. Starting at $(x,0,s)$, as long as the third coordinate is at least two, each round takes $(x,y,z)$ to $(x,y+1,z-2)$. After $\floor{s/2}$ rounds, we have $y=\floor{s/2}$ and $z\in\{0,1\}$. If $s=0$, then propagation reaches the last triple of its level. If $s>0$, then the next propagation step gives $(x,y+z-1,0)$. A triple with first coordinate $x+1$ follows in that level precisely when $y+z\ge2$, or equivalently, when $s\ge3$. In that case it is the first triple with first coordinate $x+1$, namely $(x+1,0,y+z-2)$, where
$y+z-2=\floor{\frac{s-3}{2}}.$
Thus, when the first coordinate increases from $x$ to $x+1$, the new third coordinate is at most $s/2$.

Starting from $(0,0,Q)$, the first coordinate can therefore increase at most $\floor{\log_2 Q}$ times before the next jump. If another jump occurs, then propagation reaches the last triple $(u,0,0)$ of its level, with $u\le\floor{\log_2 Q}$. The new source has reflected weight $u-1$. Hence, successive positive reflected jump weights decrease at least as fast as repeated base-$2$ logarithms, giving $O(\log^* n)$ jumps in this final range. Combining the three ranges gives $J=\Theta(\log^* n)$, as required.
\end{proof}

\section{Further directions}

For grids with equal side lengths, the difference between the diameter bound and the cooling number is $2\log_2 n+O(1)$ in dimension two and $\Theta(\log^* n)$ in dimension three, by Corollary~\ref{cor:exactsquare} and Theorem~\ref{thm:cubic-iterated-log}, respectively. It would be interesting to determine the order of this difference for each fixed $d\ge4$.

Two related problems are to determine when~\eqref{eq:recurrence} gives the exact cooling number and when the sources can be chosen so that each cooled set has minimum boundary among sets of the same cardinality. Strong products of two paths are one family to consider, since their boundary profiles~\cite{Wang} and bounds on their cooling numbers~\cite{products} are known.

\section{Acknowledgments}
The author was supported by a grant from NSERC.


\begin{thebibliography}{99}

\bibitem{strongpaths}
S.\ Ambrose, E.\ Angelone, J.\ Chen, D.\ Ma, A.\ Ortiz San Miguel, W.\ Watanabe, S.\ Whitcomb, S.\ Wu, Burning games on strong path products, Preprint 2026.

\bibitem{BL}
B.\ Bollob\'as, I.\ Leader, Compressions and isoperimetric inequalities, \emph{Journal of Combinatorial Theory, Series A} \textbf{56} (1991), 47--62.

\bibitem{invitation}
A.\ Bonato, \emph{An Invitation to Pursuit-Evasion Games and Graph Theory}, Student Mathematical Library \textbf{97}, American Mathematical Society, Providence, 2022.

\bibitem{survey}
A.\ Bonato, A survey of graph burning, \emph{Contributions to Discrete Mathematics} \textbf{16} (2021), 185--197.

\bibitem{products}
A.\ Bonato, M.\ Carr, C.\ Jones, T.G.\ Marbach, T.\ Mishura, Cooling graph products, Preprint 2026.

\bibitem{liminal}
A.\ Bonato, T.G.\ Marbach, J.\ Marcoux, T.\ Mishura, Between burning and cooling: liminal burning on graphs, \emph{Discrete Mathematics} \textbf{349} (2026), Article No.\ 115198.

\bibitem{cooling}
A.\ Bonato, H.\ Milne, T.G.\ Marbach, T.\ Mishura, How to cool a graph, in: \emph{Modelling and Mining Networks (WAW 2024)}, Lecture Notes in Computer Science \textbf{14671}, Springer, Cham, 2024, 115--129.

\bibitem{burninggame}
N.\ Chiarelli, V.\ Ir\v{s}i\v{c} Chenoweth, M.\ Jakovac, W.B.\ Kinnersley, M.\ Mikala\v{c}ki, The burning game on graphs, \emph{Discrete Mathematics} \textbf{349} (2026), Article No.\ 115027.

\bibitem{GKP}
R.L.\ Graham, D.E.\ Knuth, O.\ Patashnik, \emph{Concrete Mathematics: A Foundation for Computer Science}, 2nd ed., Addison-Wesley, Reading, MA, 1994.

\bibitem{HIK}
R.\ Hammack, W.\ Imrich, S.\ Klav\v{z}ar, \emph{Handbook of Product Graphs}, 2nd ed., CRC Press, Boca Raton, 2011.

\bibitem{moghadam}
H.S.\ Moghadam, \emph{Compression Operators and a Solution to the Bandwidth Problem of the Product of $n$ Paths}, Ph.D. thesis, University of California, Riverside, 1983.

\bibitem{OS}
Y.\ Otachi, R.\ Suda, Bandwidth and pathwidth of three-dimensional grids, \emph{Discrete Mathematics} \textbf{311} (2011), 881--887.

\bibitem{SW}
K.A.\ Sim, K.B.\ Wong, On the cooling number of the generalized Petersen graphs, \emph{AIMS Mathematics} \textbf{9} (2024), 36351--36370.

\bibitem{Wang}
R.\ Wang, Discrete isoperimetric inequalities on the strong products of paths, \emph{Discrete Mathematics, Algorithms and Applications}, published online November 23, 2026.

\bibitem{west}
D.B.\ West, \emph{Introduction to Graph Theory}, 2nd ed., Prentice Hall, Upper Saddle River, 2001.

\end{thebibliography}
\end{document}